\documentclass[12pt, reqno]{amsart}
\usepackage{amsfonts,amssymb,graphicx,enumerate,youngtab}
\usepackage{fourier}

\numberwithin{equation}{section}

\theoremstyle{definition}

\theoremstyle{plain}
\newtheorem{theorem}{Theorem}[section]

\newtheorem{lemma}[theorem]{Lemma}

\newcommand{\CC}{\mathbf{C}}
\newcommand{\HH}{\mathbf{H}}
\newcommand{\RR}{\mathbf{R}}

\newcommand{\A}{\mathcal{A}}
\newcommand{\cC}{\mathcal{C}_\mathbf{R}}

\newcommand{\fp}{\mathfrak{p}}

\newcommand{\la}{\langle}
\newcommand{\ra}{\rangle}

\begin{document}

\title{A non-abelian Hodge theorem for quaternionic reflection groups}

\author{Stephen Griffeth}

\address{Instituto de Matem\'aticas \\ Universidad de Talca \\ sgriffeth@utalca.cl}

\maketitle

\begin{abstract}
We prove a version of Simpson's non-abelian Hodge theorem for a quaternionic reflection group $W$, in which the role of Higgs bundles is played by finite-dimensional representations of the twisted group ring of $W$ with coefficients in the symmetric algebra of its reflection representation, and the role of local systems is played by finite-dimensional representations of the corresponding symplectic reflection algebra.
\end{abstract}

\section{Introduction and statement of the main theorem}

\subsection{Aim} Given a quaternionic reflection group $W$ acting on $V$, we obtain the corresponding \emph{symplectic reflection algebra} $H_{t,c}=H_{t,c}(W,V)$ of \cite{EtGi}, which depends on a parameter $(t,c)$. As part of our ongoing program (see e.g. \cite{Gri2}, \cite{CaGr}, and \cite{GrGu}) to better understand the connection between Haiman's work on Macdonald polynomials, diagonal coinvariant rings, and Hilbert schemes and the representation theory of symplectic reflection algebras, in \cite{Gri} we introduced a procedure, which we call \emph{rotation}, producing representations of $S(V) \rtimes W$ from representations of the symplectic reflection algebra $H_{t,c}$. The rotation of representations is a non-commutative analog of the rotation of complex structures studied for instance in \cite{Nak} and \cite{Wil}, relating the Hilbert scheme to the Calogero-Moser space. The purpose of this paper is to characterize the representations of $S(V) \rtimes W$ that arise via rotation from irreducible representations of $H_{t,c}$. The answer is exactly analogous to the relation found in \cite{Sim} between Higgs bundles and local systems on a compact K\"ahler manifold.  In the remainder of this introduction we will give precise definitions of all the objects involved, in order to state the main theorem, the proof of which occupies the remainder of the paper.

\subsection{Quaternions} The division ring $\HH$ of \emph{quaternions} is the $\RR$-algebra with basis $1,i,j,k$ and multiplication determined by $i^2=j^2=k^2=ijk=-1$. Given a quaternion $q=a+bi+cj+dk$ its \emph{conjugate} is $\overline{q}=a-bi-cj-dk$; conjugation is an involutive anti-automorphism of the $\RR$-algebra $\HH$. The field $\CC$ of complex numbers embeds in $\HH$ in many ways, but we will fix the particular embedding sending $z=a+b\sqrt{-1}$ to the quaternion $a+bi$. Given a $\CC$-vector space $V$ and a $\CC$-conjugate linear endomorphism $j$ of $V$ satisfying $j^2=-1$, we obtain the structure of a left $\HH$-vector space on $V$. We will work below with both right and left $\HH$-vector spaces. Given either of these structures, via the embedding of $\CC$ in $\HH$ we have fixed, we obtain the structure of a \emph{left} $\CC$-vector space.

\subsection{Data} \label{data} As in \cite{Gri}, our input here is a finite-dimensional right $\HH$-vector space $V$ equipped with a function $(\cdot,\cdot):V \times V \to \HH$ such that
$$(u,v_1 a_1+v_2 a_2)=(u,v_1)a_1+(u,v_2)a_2, \quad (u,v)=\overline{(v,u)}, \quad \text{and} \quad (t,t)>0$$ for all $a_1,a_2 \in \HH$, $u,v,v_1,v_2 \in V$, and $t \in V \setminus \{0 \}$, together with a finite group $W$ of $\HH$-linear automorphisms of $V$ such that
$$(wu,wv)=(u,v) \quad \hbox{for all $u,v \in V$ and $w \in W$.}$$ We write
$$(u,v)=\la u,v \ra+j \omega(u,v)$$ for a (complex) metric $\la \cdot,\cdot \ra$ and a symplectic form $\omega$ on the underlying $\CC$-vector space $V$. We will repeatedly use the relations
$$\omega(uj,v)=-\la u,v \ra, \ \la uj,vj \ra=\overline{\la u,v \ra} \ \text{and} \ \omega(uj,vj)=\overline{\omega(u,v)} \quad \hbox{for all $u,v \in V$,} $$ as well as the fact that if $x_1,\dots,x_n$ is an orthonormal $\HH$-basis of $V$, then setting $y_p=x_pj$ gives $x_1,\dots,x_n,y_1,\dots,y_n$ a $\CC$-basis of $V$ that is $\la \cdot,\cdot \ra$-orthonormal and satisfies $$\omega(x_p,x_q)=0=\omega(y_p,y_q) \quad \text{and} \quad \omega(x_p,y_q)=\delta_{pq} \quad \hbox{for all $1 \leq p,q \leq n$.}$$

\subsection{Reflections, parameters, and the symplectic reflection algebra} A \emph{reflection} is an element $r \in W$ with fixed space of $\HH$-codimension $1$. Its fixed space is thus a (quaternionic) hyperplane $H$ in $V$, and we write $R$ for the set of reflections in $W$ and
$$\A=\{\mathrm{fix}(r) \ | \ r \in R\}$$ for the set of reflecting hyperplanes. For each $H \in \A$ we let $\pi_H:V \to H^\perp$ be the orthogonal projection and define
$$\omega_H(x,y)=\omega(\pi_H(x),\pi_H(y)) \quad \hbox{for $x,y \in V$.}$$ We also set $W_H$ equal to the subgroup of $W$ fixing $H$ pointwise; each non-identity element of $W_H$ is a reflection and each reflection in $W$ belongs to exactly one of these subgroups.

We write $\cC$ for the set of pairs $(t,c)$ where $t \in \RR$ and $c=(c_r)_{r \in R}$ is a collection of complex numbers satisfying $c_{r^{-1}}=\overline{c_r}$ and $c_{w r w^{-1}}=c_r$ for all $r \in R$ and $w \in W$. Given $(t,c) \in \cC$ we write $\omega_{t,c}$ for the function $V \times V \to \CC W$ defined by
$$\omega_{t,c}(x,y)=t \omega(x,y)+\sum_{H\in \A} \omega_H(x,y) \sum_{r \in W_H \setminus \{1 \}} c_r r.$$

Regarding $V$ as a $\CC$-vector space we consider the tensor algebra $T(V)$ of $V$, and the twisted group ring $T(V) \rtimes W$. The \emph{symplectic reflection algebra} is the quotient $H_{t,c}=H_{t,c}(W,V)$ of $T(V) \rtimes W$ by the smallest ideal enforcing the relations
$$[x,y]=\omega_{t,c}(x,y) \quad \hbox{for all $x,y \in V$.}$$ In particular, we have $H_{0,0}=S(V) \rtimes W$, the twisted group ring of $W$ with coefficients in the symmetric algebra $S(V)$ of $V$.

\subsection{Metrics} \label{metrics} Now suppose $M$ is a finite-dimensional \emph{left} $\CC$-vector space. \label{metrics} A \emph{Hermitian form} on $M$ is a function $h:M \times M \to \CC$ such that $$h(u,a_1 v_1+a_2 v_2)=a_1 h(u,v_1)+a_2 h(u,v_2) \quad \text{and} \quad h(u,v)=\overline{h(v,u)}$$ for all $u,v,v_1,v_2 \in M$ and all $a_1,a_2 \in \CC$. A \emph{metric} on $M$ is a positive definite Hermitian form $h$ on $M$. 

\subsection{The space of actions of $V$ on $M$} Let $V$ and $W$ be as in \ref{data} and let $M$ be a finite-dimensional $\CC W$-module, so that $\mathrm{End}_\CC(M)$ is also a $\CC W$-module. Regard $V$ as a left $\CC W$-module via the inclusion $\CC \hookrightarrow \HH$. A ($W$-equivariant) \emph{action} of $V$ on $M$ is a map $\alpha:V \to \mathrm{End}_\CC(M)$ of $\CC W$-modules. In other words it is a $\CC$-linear map such that as operators on $M$ we have
$$\alpha(w(v))=w \alpha(v) w^{-1} \quad \hbox{for all $v \in V$ and $w \in W$.}$$ Thus an action $\alpha$ produces the structure of a $T(V) \rtimes W$-module on $M$.

We will write $$A(M)=\mathrm{Hom}_{\CC W}(V,\mathrm{End}_\CC(M))$$ for the space of all actions of $V$ on $M$. Given an action $\alpha \in A(M)$, its \emph{commutator} is the map
$$C_\alpha: \Lambda^2(V) \to \mathrm{End}_\CC(M) \quad \text{defined by} \quad C_\alpha(x \wedge y)=[\alpha(x),\alpha(y)] \quad \hbox{for all $x,y \in V$.}$$ We distinguish two important cases: when $C_\alpha=0$ we obtain an action of $S(V) \rtimes W$ on $M$, and when $C_\alpha=\omega_{t,c}$ for some parameter $(t,c)$, we obtain an action of $H_{t,c}$ on $M$. In general, given $(t,c) \in \cC$ we write
$$A_{t,c}(M)=\{\alpha \in A(M) \ | \ C_\alpha=\omega_{t,c} \},$$ so that $A_{0,0}(M)$ may be thought of as the set of $S(V) \rtimes W$-module structures on $M$ extending the given $W$-module structure, while $A_{t,c}(M)$ plays the same role for $H_{t,c}$.

Let $G=\mathrm{Aut}_{\CC W}(M)$ be the group of $\CC W$-module automorphisms of $M$. The group $G$ then acts on $\mathrm{End}_\CC(M)$ by conjugation, and this induces an action of $G$ on $A(M)$.

\subsection{The space of metrics on $M$ and quaternionic structures on $A(M)$} As above we fix a finite-dimensional $\CC W$-module $M$. We will write $\mathrm{Met}_W(M)$ for the space of all $W$-invariant metrics on $M$. The reductive group $G=\mathrm{Aut}_{\CC W}(M)$ acts transitively on this space, and the subgroup $K \leq G$ fixing a particular metric is a maximal compact subgroup of $G$.

Given a metric $h$ on $M$ and $B \in \mathrm{End}_\CC(M)$ we will write $B^h$ for the $h$-adjoint of $B$. We then define an operator $j$ on $A(M)$ by the rule
$$(j \alpha)(x)=\alpha(xj)^h \quad \hbox{for $ x \in V$.}$$ This operator is $\CC$ conjugate-linear and satisfies $j^2=-1$, so defines the structure of a left $\HH$-vector space on $A(M)$ (note that $j\alpha$ is indeed $W$-equivariant since $W$ acts $\HH$-linearly on $V$ by hypothesis, and preserves the metric $h$). We define \footnote{Our convention here is different from \cite{Gri}: the rotation $\rho_h$ from that paper is here called $\lambda_h$. Our use of right and left here corresponds to clockwise and counter-clockwise rotations in the $j$-phase plane. Thinking of SRA module structures as more rigid and obtained via right rotation, it is meant to recall the mnemonic \emph{righty tighty lefty loosey}.} the operators of \emph{left} and \emph{right rotation} on $A(M)$ by
$$\lambda_h(\alpha)=(1+j)\alpha \quad \text{and} \quad \rho_h(\alpha)=\frac{1}{2}(1-j) \alpha \quad \hbox{for $\alpha \in A(M)$.}$$ Evidently $\lambda_h  \rho_h=1=\rho_h \lambda_h$. Since the $h$-adjoint of an operator does not change if we multiply $h$ by a positive real number, it is frequently convenient to identify metrics which are positive scalar multiples of one another.

\subsection{Chern classes and stability for $S(V) \rtimes W$-modules} Suppose that $M$ is a $S(V) \rtimes W$-module (equivalently, that $M$ is a $\CC W$-module and that we have fixed some $\alpha \in A(M)$ with $C_\alpha=0$). The \emph{first Chern class} of $M$ is the $\RR$-linear map $\mathrm{ch}_1(M): \cC \to \RR$ defined by $$\mathrm{ch}_1(M)(t,c)=\mathrm{tr}_M \left(nt+\sum_{r \in R} c_r r \right).$$ The $S(V) \rtimes W$-module $M$ is \emph{$(t,c)$-stable} if for all non-zero submodules $N$ of $M$ with $N \neq M$, we have $$\mathrm{ch}_1(N)(t,c)>\mathrm{ch}_1(M)(t,c).$$ The \emph{second Chern class} of $M$ is the function $\mathrm{ch}_2(M): \cC \to \RR$ given by
$$\mathrm{ch}_2(M)(t,c)=n(n-1) t^2 \mathrm{dim}_\CC(M)+2(n-1)t \sum_{r \in R} c_r \mathrm{tr}_M(r)+\sum_{r_1,r_2 \in R} c_{r_1}c_{r_2} (1-\frac{1}{2}\mathrm{tr}_V(\pi_{r_1} \pi_{r_2}))\mathrm{tr}_M(r_1 r_2),$$ where $\pi_r$ denotes the orthogonal projection onto $\mathrm{fix}_V(r)^\perp$. It is a homogeneous quadratic function of the parameter $(t,c)$.

\subsection{Simpson structures} Given a $\CC W$-module $M$ that is finite-dimensional as a $\CC$-vector space, a \emph{$(t,c)$-Simpson structure} on $M$ is a triple $(\alpha,h,\beta)$ such that $h$ is a $W$-invariant metric on $M$, and $\alpha,\beta \in A(M)$ satisfy
$$C_\alpha=0, \quad C_\beta=\omega_{t,c}, \quad \text{and} \quad \beta=\rho_h(\alpha).$$ Thus a Simpson structure consists of a metric and two module structures on $M$, one for $S(V) \rtimes W$ and one for $H_{t,c}$, related by the rotation arising from the metric. We consider two Simpson structures $(\alpha,h_1,\beta)$ and $(\alpha,h_2,\beta)$ equivalent if $h_1=r h_2$ for some positive real number $r \in \RR_{>0}$ (one might additionally mod out by the evident action of $G=\mathrm{Aut}_{\CC W}(M)$; we leave the obvious changes necessary for that perspective to the reader). We will write $S_{t,c}(M)$ for the set of equivalence classes of $(t,c)$-Simpson structures on $M$ in which $\alpha$ is $(t,c)$-stable and has both Chern classes $0$, and $\beta$ is irreducible.

\subsection{The non-abelian Hodge correspondence for $W$} 

We can now state our main theorem.
\begin{theorem} \label{main}
Let $M$ be a $\CC$-finite-dimensional $\CC W$-module and fix $(t,c) \in \cC$. The projections onto the first and last coordinates are bijections of $S_{t,c}(M)$ onto the subsets of $A_{0,0}(M)$ and $A_{t,c}(M)$ consisting, respectively, of $(t,c)$-stable $S(V) \rtimes W$-module structures on $M$ both of whose Chern classes vanish at $(t,c)$ and of irreducible $H_{t,c}$-module structures on $M$.
\end{theorem} When $(t,c)=(0,0)$, the Chern classes vanish and stability is the same thing as irreducibility, so the theorem amounts to the statement that there is a unique (up to positive scalars) $W$-invariant metric on an irreducible $S(V) \rtimes W$-module $M$ making the operators $\alpha(x)$ normal. We give the proof of the theorem for general $(t,c)$ in the remainder of the paper. 

We note that this theorem is the analog of Corollary 1.3 of \cite{Sim} (replacing semisimple and polystable by irreducible and stable, respectively), where the relevant metrics are called \emph{harmonic}. Our Simpson structures play the role of what Simpson calls \emph{harmonic bundles}.

\subsection{AI use disclosure} As in \cite{Gri}, the strategy here and all the writing are mine, but Claude Fable 5.2 played a significant tactical role, for instance in the proof of Theorem \ref{king}, as well as providing numerous excellent suggestions for revisions. And as in \cite{Gri}, had these interactions occurred with a human then co-authorship would definitely have been appropriate.

\section{Proof} 

\subsection{New metrics from old} Given a metric $h$ on $M$ we obtain a conjugate-linear isomorphism $d_h:M \to M^*$ sending $v \in M$ to $h(v, \cdot) \in M^*$. We obtain a metric on $M^*$ by defining
$$h(d_h u,d_h v)=h(v,u).$$ Likewise, given metrics $h_1$ and $h_2$ on $M_1$ and $M_2$ we obtain a metric on $M_1 \otimes M_2$ by defining
$$h_1 \otimes h_2( u_1 \otimes u_2,v_1 \otimes v_2)=h_1(u_1,v_1) h_2(u_2,v_2) \quad \hbox{for $u_1,v_1 \in M_1$ and $u_2,v_2 \in M_2$.}$$ Combining this with the previous construction gives a metric on $\mathrm{Hom}_\CC(M_1,M_2) \cong M_1^* \otimes M_2$, which may also be described via the formula
$$(A,B)=\mathrm{tr}(A^* B) \quad \hbox{for $A,B \in \mathrm{Hom}_\CC(M_1,M_2)$,}$$ where $A^*:M_2 \to M_1$ denotes the adjoint of $A$ with respect to the given metrics.

Given a metric $h$ on $M$, we obtain metrics on all tensor powers $M^{\otimes m}$ and hence on the quotient spaces $\Lambda^m(M)$ and $\mathrm{Sym}^m(M)$, upon identifying these with summands of $M^{\otimes m}$ via the metric. If $e_1,\dots,e_d$ is an orthonormal basis of $M$ then the vectors
$$\frac{1}{\sqrt{2}}(e_p \otimes e_q - e_q \otimes e_p)=\sqrt{2} e_p \wedge e_q$$ for $1 \leq p < q \leq d$ are an orthonormal basis of $\Lambda^2(M)$. Given $h \in \mathrm{Met}_W(M)$, by combining $h$ with the metric on $V$ specified in \ref{data} we obtain metrics on $A(M)$ and on $\mathrm{Hom}_\CC(\Lambda^2(V),\mathrm{End}_\CC(M))$. Since we never vary the metric on $V$, we will use the symbol $h$ as well for these metrics, hoping it will not cause confusion.

\subsection{A trace identity} We will need the following  observation: for any $\alpha \in A(M)$,
\begin{equation} \label{trace 0}
\mathrm{tr}_M(C_\alpha(x \wedge y) w)=0 \quad \hbox{for all $w \in W$, $x \in V$, and $y \in \mathrm{fix}_V(w)$.}
\end{equation}

\subsection{Contraction via the symplectic form $\omega$}

The symplectic form $\omega \in \Lambda^2(V^*)$ induces an isomorphism $V \to V^*$ by sending $v \in V$ to $\omega(v,\cdot) \in V^*$, and hence an isomorphism $\Lambda^2(V) \to \Lambda^2(V^*)$. We will write $\omega^{-1} \in \Lambda^2(V)$ for the inverse image of $\frac{1}{2}\omega$ by this isomorphism. If $x_1,\dots,x_n,y_1,\dots,y_n$ is a $\CC$-basis of $V$ such that $$\omega(x_p,x_q)=0=\omega(y_p,y_q) \quad \text{and} \quad \omega(x_p,y_q)=\delta_{pq} \quad \hbox{for all $1 \leq p,q \leq n$,}$$ then 
$$\omega^{-1}=\sum_{p=1}^n x_p \wedge y_p.$$ Given $F \in \mathrm{Hom}_\CC(\Lambda^2(V),\mathrm{End}_\CC(M))$ we will write $$F(\omega^{-1})=\sum_{p=1}^n F(x_p \wedge y_p) \in \mathrm{End}_\CC(M)$$ for its value at $\omega^{-1}$. Thus for instance $\omega(\omega^{-1})=n$ and for $H \in \A$, by choosing a unit vector $x_1$ spanning $H^\perp$ and completing it to an orthonormal $\HH$-basis $x_1,x_2,\dots,x_n$ of $V$ (with $x_2,\dots,x_n \in H$) we obtain
$$\omega_H(\omega^{-1})=\sum_{p=1}^n \omega(\pi_H(x_p) \wedge \pi_H(x_pj))=1.$$ The particular endomorphism $\omega_{t,c}(\omega^{-1})$ of $M$ plays a central role. It may be expressed as
\begin{equation} \label{omegatc contraction} \omega_{t,c}(\omega^{-1})=t \omega(\omega^{-1})+\sum_{H \in \A} \omega_H(\omega^{-1}) \sum_{r \in W_H \setminus \{ 1 \}} c_r r=nt+\sum_{r \in R} c_r r.\end{equation} The right-hand side of this formula is a central element of $\CC W$ and (thanks to the reality of the parameters) it is self-adjoint, $$\omega_{t,c}(\omega^{-1})^h=\omega_{t,c}(\omega^{-1}).$$ Part (a) of the next lemma generalizes this.

\begin{lemma}\label{contraction identities}
\begin{itemize}
\item[(a)] If $F \in \mathrm{Hom}_\CC(\Lambda^2(V), \mathrm{End}_\CC(M))$ satisfies $F(xj \wedge yj)=F(x \wedge y)^h$ for all $x,y \in V$ then $F(\omega^{-1})^h=F(\omega^{-1})$.
\item[(b)] If $\beta \in A(M)$ is such that $C_\beta$ satisfies the hypothesis of part (a), then 
$$\left| C_\beta \right|^2=2\left| C_\beta(\omega^{-1}) \right|^2 \quad \text{and} \quad h(C_\beta,\omega_{t,c})=2h(C_\beta(\omega^{-1}),\omega_{t,c}(\omega^{-1})).$$
\end{itemize}
\end{lemma}
\begin{proof}
We fix an orthonormal $\HH$-basis $x_1,\dots,x_n$ of $V$. Then for (a) our hypothesis implies
$$F(\omega^{-1})^h=\sum_{p=1}^n F(x_p \wedge x_pj)^h=\sum_{p=1}^n F(-x_p j \wedge x_p)=F(\omega^{-1}).$$ For (b) we first note that $C_\beta(a \wedge bj)^h=C_\beta(b \wedge aj)$ by hypothesis; we will repeatedly use this. We begin by computing
$$h(C_\beta,\omega)=2\sum_{p=1}^n h(C_\beta(x_p \wedge x_pj), \omega(x_p \wedge x_p j))=2\sum_{p=1}^n h(C_\beta(x_p \wedge x_p j),1)=0$$ and likewise $0=h(C_\beta(\omega^{-1}),\omega(\omega^{-1}))$ since $C_\beta(a \wedge b)$ has trace zero on $M$. Next fix $H \in \A$ and suppose $x_1$ is a unit vector in $H^\perp$ and $x_2,\dots,x_n$ is an orthonormal $\HH$-basis of $H$. Then
$$h\left(C_\beta,\omega_H \sum_{r \in W_H \setminus \{1 \}} c_r r \right)=2 h\left(C_\beta(x_1 \wedge x_1 j), \sum_{r \in W_H \setminus \{1 \}}  c_r r\right)=2 \mathrm{tr}_M\left(C_\beta(x_1 \wedge x_1 j) \sum_{r \in W_H \setminus \{1 \}}  c_r r\right).$$ On the other hand, \eqref{trace 0} gives
$$h\left(C_\beta(\omega^{-1}), \omega_H(\omega^{-1}) \sum_{r \in W_H \setminus \{1 \}} c_r r \right)=h\left(\sum_{p=1}^n C_\beta(x_p \wedge x_pj),\sum_{r \in W_H \setminus \{1 \}} c_r r\right)= \mathrm{tr}_M\left(C_\beta(x_1 \wedge x_1 j) \sum_{r \in W_H \setminus \{1 \}}  c_r r\right).$$ Thus summing all these gives
$$h(C_\beta,\omega_{t,c})=2h(C_\beta(\omega^{-1}),\omega_{t,c}(\omega^{-1}))$$ as claimed. 

Finally we establish the first identity in part (b). Writing $e_p=x_p$ and $e_{n+p}=x_pj$  for $p=1,\dots,n$ we have
\begin{align*}\frac{1}{2} h(C_\beta,C_\beta)&=\sum_{1 \leq p<q \leq 2n} h(C_\beta(e_p \wedge e_q),C_\beta(e_p \wedge e_q))=\sum_{1 \leq p<q \leq 2n} \mathrm{tr}_M(C_\beta(e_p \wedge e_q)^hC_\beta(e_p \wedge e_q)) \\
&=\sum_{1 \leq p<q \leq 2n} \mathrm{tr}_M(C_\beta(e_pj \wedge e_qj)C_\beta(e_p \wedge e_q)) \\
&=-\sum_{1 \leq p<q \leq 2n} \left( \mathrm{tr}_M(C_\beta(e_pj \wedge e_p)C_\beta(e_q \wedge e_q j))+
\mathrm{tr}_M(C_\beta(e_pj \wedge e_q)C_\beta(e_q j \wedge e_p)) \right)\\
&=2 h(C_\beta(\omega^{-1}),C_\beta(\omega^{-1}))-\frac{1}{2} h(C_\beta,C_\beta),
\end{align*} finishing the proof.
\end{proof}

\subsection{A norm identity}
The following norm identity plays the same role in this paper as Lemma 2.4 from \cite{Gri}. But its proof is much easier.
\begin{lemma} \label{norm identity}
Suppose $\alpha \in A(M)$ satisfies $C_\alpha=0$ and $h \in \mathrm{Met}_W(M)$. Let $\beta=\rho_h(\alpha)$ be the right rotation of $\alpha$ with respect to $h$. Then
$$\left|C_\beta-\omega_{t,c} \right|^2=2\left|C_\beta(\omega^{-1})-\omega_{t,c}(\omega^{-1}) \right|^2+\left|\omega_{t,c}\right|^2-2\left|\omega_{t,c}(\omega^{-1}) \right|^2,$$ and in particular $\beta$ is a representation of $H_{t,c}$ if and only if 
$$C_\beta(\omega^{-1})=\omega_{t,c}(\omega^{-1}) \quad \text{and} \quad \left|\omega_{t,c}\right|^2=2\left|\omega_{t,c}(\omega^{-1}) \right|^2.$$
\end{lemma}
\begin{proof}
The first assertion follows by expanding both sides using $h$ and applying (b) of Lemma \ref{contraction identities} (we need $C_\alpha=0$ so that $C_\beta$ satisfies the hypothesis of that Lemma). The second assertion follows from the first upon noting that if $C_\beta=\omega_{t,c}$ then $C_\beta(\omega^{-1})=\omega_{t,c}(\omega^{-1})$.
\end{proof}

\subsection{The moment map} The condition $C_\beta(\omega^{-1})=\omega_{t,c}(\omega^{-1})$ from the previous lemma becomes, when written out explicitly, a moment map condition. Namely for an orthonormal $\HH$-basis $x_1,\dots,x_n$ of $V$ we have
$$4 C_\beta(\omega^{-1})=\sum_{p=1}^n [\alpha(x_p)-\alpha(x_pj)^h,\alpha(x_p j)+\alpha(x_p)^h]=\sum_{p=1}^n [\alpha(x_p),\alpha(x_p)^h]+[\alpha(x_p j),\alpha(x_p j)^h].$$ So the condition may be written
\begin{equation} \label{moment condition}
\frac{1}{4}\sum_{p=1}^n [\alpha(x_p),\alpha(x_p)^h]+[\alpha(x_p j),\alpha(x_p j)^h]=nt+\sum_{r \in R} c_r  r
\end{equation} as operators on $M$. Given a metric $h \in \mathrm{Met}_W(M)$ and $\beta \in A(M)$ we write
$$\mu_h(\beta)=\sum_{p=1}^n [\beta(x_p),\beta(x_p)^h]+[\beta(x_p j),\beta(x_p j)^h].$$ By Lemma 2.4 of \cite{Gri}, if $\beta \in A_{t,c}(M)$ then $\mu_h(\beta)=0$ if and only if $\lambda_h(\beta)$ is in $A_{0,0}(M)$.

\subsection{The first Chern class and stability} In this subsection and the next we recall some definitions from the introduction. Let $M$ be a finite-dimensional $S(V) \rtimes W$-module, and let $(t,c) \in \cC$ be a (real) parameter. For any $W$-invariant metric on $M$, the element $$\omega_{t,c}(\omega^{-1})=nt+\sum_{r \in R} c_r r$$ is self-adjoint and hence acts with real eigenvalues on $M$.

We write $$\mathrm{ch}_1(M)(t,c)=\mathrm{tr}_M(nt+\sum_{r \in R} c_r r)$$ and call it the \emph{first Chern class} of $M$. It is an $\RR$-linear function $\mathrm{ch}_1(M):\cC \to \RR$. The module $M$ is \emph{$(t,c)$-stable} if for all non-zero $S(V) \rtimes W$-submodules $N$ of $M$ with $N \neq M$ we have
$$\mathrm{ch}_1(M)(t,c)<\mathrm{ch}_1(N)(t,c).$$

\subsection{The second Chern class} With the preceding hypotheses, the \emph{second Chern class} of $M$ is the function
$$\mathrm{ch}_2(M)(t,c)=\left|\omega_{t,c}(\omega^{-1}) \right|^2-\frac{1}{2}\left|\omega_{t,c}\right|^2.$$ It is a homogeneous quadratic function $\mathrm{ch}_2(M):\cC \to \RR$ which does not depend on the choice of $W$-invariant metric used to define it, and a calculation shows it may be expressed as
$$\mathrm{ch}_2(M)(t,c)=n(n-1) t^2 \mathrm{dim}_\CC(M)+2(n-1)t \sum_{r \in R} c_r \mathrm{tr}_M(r)+\sum_{r_1,r_2 \in R} c_{r_1}c_{r_2} (1-\frac{1}{2}\mathrm{tr}_V(\pi_{r_1} \pi_{r_2}))\mathrm{tr}_M(r_1 r_2),$$ where for $r \in R$ we write $\pi_r=\pi_H$ for the orthogonal projection on $H^\perp=\mathrm{fix}(r)^\perp$.

\subsection{King's theorem} 
The next theorem plays the role played by \cite{KeNe} in \cite{Gri}, and is the analog of Proposition 6.5 (cf Theorem 6.1) of  \cite{Kin} for our setup. It could be deduced (first for rational weights, then by a convexity argument in general) from King's version, but we give a full proof here for the reader's convenience.
\begin{theorem} \label{king}
Suppose $M$ is a $(t,c)$-stable $S(V) \rtimes W$-module, with corresponding action map $\alpha$, and let $x_1,\dots,x_n$ be an orthonormal $\HH$-basis of $V$. If $nt+\sum c_r r$ acts with trace zero on $M$ then there is a (unique up to positive scalars) $W$-invariant metric $h$ on $M$ such that $$\frac{1}{4}\sum_{p=1}^n [\alpha(x_p),\alpha(x_p)^h]+[\alpha(x_p j),\alpha(x_p j)^h]=nt+\sum_{r \in R} c_r  r$$ as operators on $M$.
\end{theorem}
\begin{proof}
We fix a $W$-invariant metric $h_0$ on $M$ and take all adjoints and norms with respect to it. As above we let $G$ be the group of $W$-equivariant linear automorphisms of $M$ and let $K \leq G$ be the subgroup preserving $h_0$. Put
$$\fp=\{A \in \mathrm{End}_\CC(M) \ | \ A^{h_0}=A \ \text{and} \ Aw=wA \ \hbox{for all $w \in W$} \}.$$ Given $g \in G$ there are $k \in K$ and $A \in \fp$ with $g=ke^A$.

We will abbreviate by writing $\zeta$ for the endomorphism of $M$ given by $4(nt+\sum c_r r)$. We decompose $M$ into isotypic components $M=\bigoplus_{E \in \mathrm{Irr}(\CC W)} M_E$ and let $c_E$ be the scalar by which $\zeta$ acts on $M_E$. Define a group homomorphism $\chi:G \to \RR$ by
$$\chi(g)=\sum_{E \in \mathrm{Irr}(\CC W)} c_E \log(|\mathrm{det}(g|_{M_E})|).$$ Thus
$$\chi(k)=0 \quad \text{and} \quad \chi(e^A)=\mathrm{tr}_M(A \zeta) \quad \hbox{for $k \in K$ and $A \in \fp$.}$$ We define $F:G \to \RR$ by
$$F(g)=\frac{1}{2}|g \cdot \alpha|^2-\chi(g),$$ where $g \cdot \alpha$ is the map $x \mapsto g \alpha(x) g^{-1}$, and observe that $F(kg)=F(g)$ for $k \in K$, so $F$ is determined by its values on elements of the form $e^A$, $A \in \fp$. By abuse of notation, we also write $F:\fp \to \RR$ for the function given by
$$F(A)=\frac{1}{2}|e^A \cdot \alpha|^2-\chi(e^A)=\frac{1}{2}|e^A \cdot \alpha|^2-\mathrm{tr}_M(A \zeta).$$ At a critical point $g \in G$ of $F$ we must have
$$0=\frac{d}{ds}\left( \frac{1}{2} |e^{sA} g \cdot \alpha|^2-\chi(e^{sA}g)\right)|_{s=0}=\mathrm{tr}_M( A (\mu_{h_0}(g \cdot \alpha)-\zeta)).$$ Thus if $F$ achieves its minimum at $g=e^B$ for $B \in \fp$ then we have
$$\mathrm{tr}_M(A(\mu_{h_0}(g \cdot \alpha)-\zeta))=0$$ for all $A \in \fp$, implying $\mu_{h_0}(g \cdot \alpha)=\zeta$, so that the metric $h=h_0 \cdot g$ defined by $h(u,v)=h_0(gu,gv)$ works. We must therefore show $F$ achieves a minimum on $\fp$. 

Given $A \in \fp$, let $M=\bigoplus_{\lambda \in \RR} M_\lambda$ be the corresponding (orthogonal, $W$-stable) eigenspace decomposition of $M$, let $\pi_\lambda:M \to M_\lambda$ be the orthogonal projection, and for $\lambda,\mu \in \RR$ let $\alpha_{\lambda \mu}=\pi_\lambda \alpha \pi_\mu$. Then
$$e^{sA} \cdot \alpha=\sum_{\lambda, \mu \in \RR} e^{s (\lambda-\mu)} \alpha_{\lambda \mu}$$ so that
\begin{equation} \label{F expression}
F(sA)=\frac{1}{2} \sum_{\lambda, \mu \in \RR} e^{2s(\lambda-\mu)} |\alpha_{\lambda \mu}|^2-s\cdot \mathrm{tr}_M(A \zeta)
\end{equation} is a convex function of $s$ with $F(A+\lambda \cdot 1)=F(A)$ since $\mathrm{tr}_M(\zeta)=0$. Thus we must show $F$ achieves a minimum on the set $\fp_0$ of trace zero elements of $\fp$.

Given  a non-zero $A \in \fp_0$ we claim $\lim_{s \to \infty} F(sA)=\infty$. If $\alpha_{\lambda \mu} \neq 0$ for some $\lambda>\mu$ then \eqref{F expression} proves this. Otherwise $M_{\leq \lambda}=\bigoplus_{\mu \leq \lambda} M_\mu$ is a submodule of $M$ for all $\lambda \in \RR$. Suppose now that $\lambda_1 < \lambda_2 < \cdots < \lambda_k$ are the eigenvalues of $A$ on $M$ (note that $k \geq 2$ since $A \neq 0$ has trace $0$), and let $\pi_p$ be the orthogonal projection of $M$ onto $M_{\leq \lambda_p}$. Then 
$$A=\lambda_k \cdot 1-\sum_{p=1}^{k-1} (\lambda_{p+1}-\lambda_p) \pi_p \quad \implies \quad -\mathrm{tr}_M(A \zeta)=-\lambda_k \mathrm{tr}_M(\zeta)+\sum_{p=1}^{k-1} (\lambda_{p+1}-\lambda_p) \mathrm{tr}_{M_{\leq \lambda_p}}(\zeta)>0$$ by stability of $M$. This proves our claim that  $\lim_{s \to \infty} F(sA)=\infty$ in case $\alpha_{\lambda\mu}=0$ for all $\lambda > \mu$.

Now let $X=\{A \in \fp_0 \ | \ F(A) \leq F(0) \}$, which is a closed subset of $\fp_0$. We claim it is bounded. Otherwise there is a sequence of elements of$X$ with norms tending to infinity, and by passing to a subsequence we may assume that there are $A_p \in X$ with $|A_p| \to \infty$ and $A_p/|A_p|$ converging to $A \in \fp_0$ with $|A|=1$. Now fix $s_1 \geq 0$. For $p$ large enough we have $|A_p| \geq s_1$ and by convexity of $F(s A_p/|A_p|)$ we have
$$F(s_1 A_p/|A_p|) \leq \max\{F(0),F(A_p) \} \leq F(0) \quad \implies \quad F(s_1 A) \leq F(0) \ \hbox{for all $s_1 \geq 0$,}$$ contradiction. Thus $X$ is bounded, hence compact. The minimum of $F$ on $X$ is then its minimum, and we have established the existence of $h$.

For uniqueness, we suppose $h_1$ and $h_2$ are $W$-invariant metrics on $M$ with $\mu_{h_1}(\alpha)=\zeta=\mu_{h_2}(\alpha)$. In the above argument we may take $h_0=h_1$ and suppose $h_2=h_1 \cdot e^A$ for some $A \in \fp$. The function $f(s)=F(sA)$ is convex with $f'(0)=0=f'(1)$, hence $f$ is constant on $[0,1]$ and so $f''(0)=0$.  By \eqref{F expression} the eigenspaces $M_\lambda$ are submodules of $M$, so by stability there is at most one. Thus $A$ is a scalar and $h_2=r h_1$ for some $r \in \RR_{>0}$.
\end{proof}

\subsection{Proof of Theorem \ref{main}} When combined with the next lemma, the preceding results together with Lemma 2.3 and Theorem 2.5 of \cite{Gri} prove Theorem \ref{main}.

\begin{lemma}
Let $M$ be a $\CC W$-module with $\mathrm{dim}_\CC(M) < \infty$ and let $(\alpha,h,\beta)$ be a $(t,c)$-Simpson structure on $M$. Then the Chern classes of $\alpha$ are zero at $(t,c)$, and moreover $\beta$ is irreducible if and only if $\alpha$ is $(t,c)$-stable.
\end{lemma}
\begin{proof}
We have $\beta=\rho_h(\alpha)$ so by Lemma \ref{norm identity} the Chern classes of $\alpha$ are zero at $(t,c)$ and we have
$$\mu_h(\alpha)=4 (nt+\sum_{r \in R} c_r r)$$ as operators on $M$. Likewise, since $\alpha=\lambda_h(\beta)$ defines a representation of $S(V) \rtimes W$ on $M$, Lemma 2.4 of \cite{Gri} shows that $\mu_h(\beta)=0$. 

Suppose now that $\alpha$ is $(t,c)$-stable, let $N \subseteq M$ be a non-zero submodule of $M$ for the structure $\beta$, and let $\pi: M \to N$ be the orthogonal projection onto $N$, which satisfies $\pi^h=\pi$. Now from $\mu_h(\beta)=0$ we obtain (with $e_p$ as in the proof of Lemma 2.1)
$$0=\mathrm{tr}_M (\pi \mu_h(\beta))=\sum_{p=1}^{2n} \mathrm{tr}_M( \pi [\beta(e_p),\beta(e_p)^h] )=\sum_{p=1}^{2n} \mathrm{tr}_M([\pi,\beta(e_p)] \beta(e_p)^h).$$ Since $N$ is stable by $\beta(e_p)$ we have $\beta(e_p) \pi=\pi \beta(e_p) \pi$ and hence $[\pi,\beta(e_p)]=\pi \beta(e_p) (1-\pi)$. Thus
$$ \mathrm{tr}_M([\pi,\beta(e_p)] \beta(e_p)^h)=\mathrm{tr}_M(\pi \beta(e_p) (1-\pi) \beta(e_p)^h)=\left|\pi \beta(e_p) (1-\pi) \right|^2$$ by using that $\pi$ and $1-\pi$ are self-adjoint idempotents. It follows by substituting this in the previous equation that $N^\perp$ is stable by all operators $\beta(x)$ for $x \in V$. Thus both $N$ and $N^\perp$ are stable by all $\beta(x)$ and all $\beta(x)^h$'s, hence by all $\alpha(x)$'s, and on each $\alpha$ is the rotation of $\beta$, so that $\mathrm{ch}_1(N^\perp)(t,c)=0$. By  $(t,c)$-stability we must have $N^\perp=0$.

Suppose that $\beta$ is irreducible on $M$, let $N$ be a non-zero $S(V) \rtimes W$-submodule of $M$, and again let $\pi$ be the orthogonal projection of $M$ on $N$. Letting $\zeta=4(nt+\sum c_r r)$ we have $\mu_h(\alpha)=\zeta$ as operators on $M$ and on the other hand
$$\mathrm{tr}_N(\zeta)=\mathrm{tr}_M(\pi \zeta)=\mathrm{tr}_M(\pi \mu_h(\alpha)),$$ so that
$$\mathrm{tr}_N(\zeta)=\sum_{p=1}^{2n} \left| \pi \alpha(e_p) (1-\pi)\right|^2 \geq 0$$ by the same computation as before, with equality implying again that $N^\perp$ and $N$ are both stable by all $\alpha(x)$'s and all $\alpha(x)^h$'s. Hence $N^\perp=0$ if equality holds, and $\alpha$ is $(t,c)$-stable.
\end{proof}

\def\cprime{$'$} \def\cprime{$'$}

\end{document}